\documentclass[article]{amsart}
\usepackage[utf8]{inputenc}

\usepackage{fullpage,hyperref,enumitem}
\usepackage{amsmath,amssymb,mathtools}
\usepackage{amsrefs}
\usepackage{amsthm}
\usepackage{tikz}
\usetikzlibrary{calc}

\theoremstyle{plain}
\newtheorem{theorem}{Theorem}

\newtheorem{proposition}{Proposition}

\theoremstyle{definition}
\newtheorem{definition}{Definition}

\newtheorem{remark}[proposition]{Remark}

\usepackage{thmtools} 
\usepackage{thm-restate}

\title{Counting Reservoirs in Permutations}

\author[Hiveley]{Aurora Hiveley}
\address[A.~Hiveley]{Department of Mathematics, Rutgers University, Piscataway, NJ 08854}
\email{\textcolor{blue}{\href{mailto:aurora.hiveley@rutgers.edu}{aurora.hiveley@rutgers.edu}}}

\author[Schneider]{Carsten Schneider}
\address[C.~Schneider]{Research Institute for Symbolic Computation, Johannes Kepler University, Linz, Austria}
\email{\textcolor{blue}{\href{mailto:carsten.schneider@risc.jku.at}{carsten.schneider@risc.jku.at}}}
\thanks{This research was funded in whole or in part by the Austrian Science Fund (FWF) grants DOI 10.55776/P33530 and DOI 10.55776/PAT1332123.}

\author[Zeilberger]{Doron Zeilberger}
\address[D.~Zeilberger]{Department of Mathematics, Rutgers University, Piscataway, NJ 08854}
\email{\textcolor{blue}{\href{mailto:doronzeil@gmail.com}{doronzeil@gmail.com}}}

\begin{document}
\begin{abstract}
  In an elegant recent paper, Aubrey Blecher and Arnold Knopfmacher derived an explicit expression, in $n$, for the \textit{expectation} of the number of a certain permutation statistic that they called ``number of reservoirs'' defined over permutations of length $n$, that implied that it is asymptotically $2 \log n$. We make further progress in studying this intriguing new permutation statistic by first deriving a linear second-order recurrence for the \textit{weight-enumerator} (generating function) that in turn implies a recurrence that expresses the $j$-th factorial moment in terms of the $(j-1)$-th. Using the powerful Mathematica package \textit{Sigma} due to the second-named author (CS), we achieved explicit expressions in terms of the Harmonic numbers as well as generalized ones (partial sums of $\zeta(k)$). Using our Maple package \textit{RESERVOIRS.txt}, we were then able to determine explicit expressions for the first $28$ moments (which turn out to be very complicated and are given in an online appendix to the present paper). With this, Maple easily found asymptotic expressions. In particular, we prove that the variance is also asymptotically $2 \log n$, and that the first $28$ scaled moments converge to those of the standard normal distribution, strongly suggesting that the number of reservoirs is \textit{asymptotically normal}.  

\end{abstract}

\maketitle

\section{Introduction} \label{sec:intro}
A permutation $\pi$ of length $n$ is an ordering of the elements in the set $\{1,2, \dots, n\}$ where $\pi[i]$ is the $i$-th element in $\pi$. We will represent a permutation $\pi$ as a bar graph where the height of the $i$-th column in the graph is precisely equal to $\pi[i]$. Then, we imagine pouring water over the top of the permutation, where water is allowed to flow off the sides of the bar graph and is subject to the standard laws of physics. The capacity of a permutation $\pi$ is then defined as the number of units of water that the bar graph retains. 

\begin{figure}[h!]
\begin{tikzpicture}
\pgfmathsetmacro{\R}{0.35}    

\node (r) at (0,0) {};

\foreach \k [count=\ki] in {3,2,7,8,1,4,6,5}    
\foreach \i in {1,...,\k}
{
\pgfmathtruncatemacro{\ii}{\i - 1}
\pgfmathtruncatemacro{\kii}{\ki-1}

\node (r\i) at ($(r)+(\ki*2*\R,\ii*2*\R)$) {};

\filldraw [draw=black!45, fill=brown!50] ($(r\i)+(-\R,-\R)$)--($(r\i)+(-\R,\R)$) -- ($(r\i)+(\R,\R)$)--($(r\i)+(\R,-\R)$) -- ($(r\i)+(-\R,-\R)$);
}

\foreach \x/\y in {2/3, 5/2,5/3,5/4,5/5,5/6, 6/5,6/6}    
{
\pgfmathtruncatemacro{\yy}{\y - 1}
\node (s) at ($(r)+(\x*2*\R,\yy*2*\R)$) {};

\filldraw [draw=cyan!50, fill=cyan!35] ($(s)+(-\R*0.975,-\R*0.975)$)--($(s)+(-\R*0.975,\R)$) -- ($(s)+(\R*0.975,\R)$)--($(s)+(\R*0.975,-\R*0.975)$) -- ($(s)+(-\R*0.975,-\R*0.975)$);
}

\end{tikzpicture}
\label{fig:bigbar}
\caption{The bar graph formed by $\pi = 32781465$ and its associated reservoirs. The capacity of $\pi$ is 8.}
\end{figure}
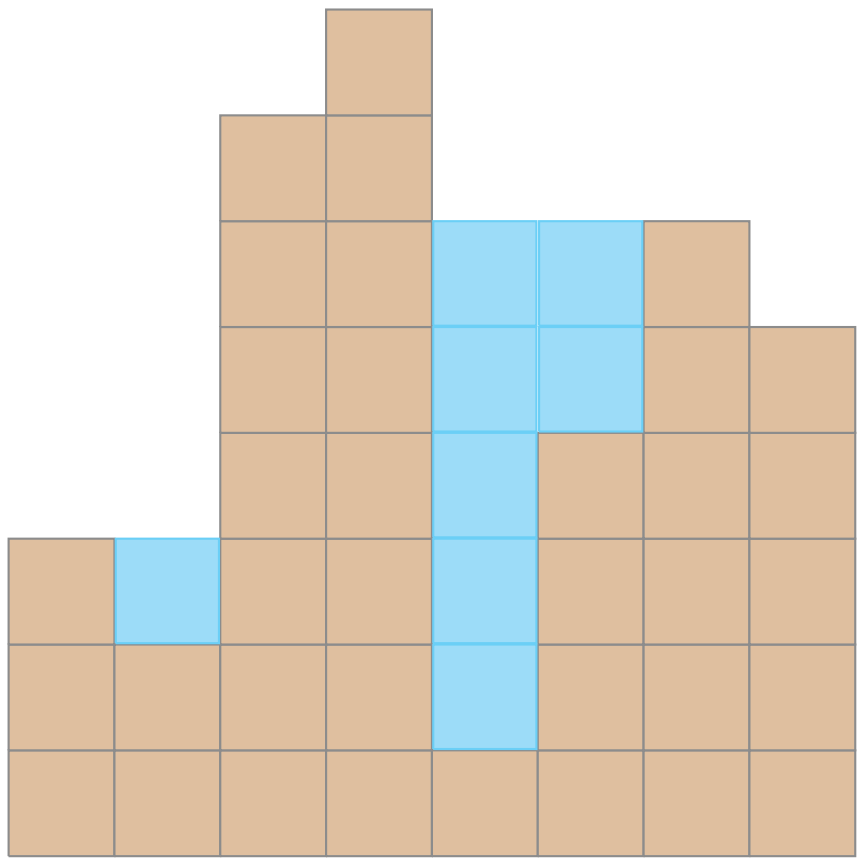

The capacity of various mathematical objects including words \cite{bk_words} \cite{mansour_catalan}, Dyck and Motzkin paths \cite{bk_dyck}, and compositions and partitions \cite{bk_compositions} \cite{mansour_partitions} \cite{mansour_partitions2} have all been previously studied. Permutations' capacities were first analyzed in \cite{bk_perms}. 

We can further refine our study of permutations' bar graphs by considering the number of connected bodies of water in the graph, otherwise referred to as reservoirs. Visually, a reservoir is easily identifiable. Mathematically, we say that a reservoir is formed by a contiguous subpermutation $\pi[i], \pi[i + 1], \dots, \pi[i + r]$ of $\pi$ such that no units of water are contained above $\pi[i]$ or $\pi[i+r]$, but each of the columns $\pi[i+1], \dots, \pi[i+r-1]$ contains at least one unit of water above it.

Blecher and Knopfmacher were the first to publish a study of permutation reservoirs in \cite{bk_permres}. They provide formulas for the total number of reservoirs and the total width of all reservoirs summed over all permutations of length $n$, that they denoted by $R(n)$ and $W(n)$, respectively. They also determine the number of reservoirs with depth $d$ (where $1 \leq d \neq n-2$) in all permutations of length $n$. Their focus is primarily on enumerating these quantities and exploring connections to the harmonic numbers.

In the present paper, we will take it much further, and derive explicit expressions for the variance, and the first 28 moments about the mean. A crucial tool was the Mathematica package {\it Sigma} due to the second-named author (CS). In addition to the combinatorial (and statistical) interest of our work, this also serves as a nice case study for the usefulness of Schneider's package in actual combinatorial enumeration.

An important first step is to derive, using \textit{human-generated combinatorial ingenuity}, a linear recurrence for the
the \textit{weight enumerator} (alias \textit{generating function})
of the number of reservoirs in all permutations of length $n$ which immediately leads to the {\it probability generating function} upon dividing by $n!$.

\section{A Weight Enumerator} \label{sec:we}
\begin{figure}[h!]
\begin{tikzpicture}
\pgfmathsetmacro{\R}{0.35}    

\node (r) at (0,0) {};

\foreach \k [count=\ki] in {3,2,1,6,5,4}    
\foreach \i in {1,...,\k}
{
\pgfmathtruncatemacro{\ii}{\i - 1}
\pgfmathtruncatemacro{\kii}{\ki-1}

\node (r\i) at ($(r)+(\ki*2*\R,\ii*2*\R)$) {};

\filldraw [draw=black!45, fill=brown!50] ($(r\i)+(-\R,-\R)$)--($(r\i)+(-\R,\R)$) -- ($(r\i)+(\R,\R)$)--($(r\i)+(\R,-\R)$) -- ($(r\i)+(-\R,-\R)$);
}

\foreach \x/\y in {2/3,3/2,3/3}    
{
\pgfmathtruncatemacro{\yy}{\y - 1}
\node (s) at ($(r)+(\x*2*\R,\yy*2*\R)$) {};

\filldraw [draw=cyan!50, fill=cyan!35] ($(s)+(-\R*0.975,-\R*0.975)$)--($(s)+(-\R*0.975,\R)$) -- ($(s)+(\R*0.975,\R)$)--($(s)+(\R*0.975,-\R*0.975)$) -- ($(s)+(-\R*0.975,-\R*0.975)$);
}

\node (t) at ($(r) + (16*\R,0)$) {};

\foreach \k [count=\ki] in {3,2,5,6,1,4}    
\foreach \i in {1,...,\k}
{
\pgfmathtruncatemacro{\ii}{\i - 1}
\pgfmathtruncatemacro{\kii}{\ki-1}

\node (t\i) at ($(t)+(\ki*2*\R,\ii*2*\R)$) {};

\filldraw [draw=black!45, fill=brown!50] ($(t\i)+(-\R,-\R)$)--($(t\i)+(-\R,\R)$) -- ($(t\i)+(\R,\R)$)--($(t\i)+(\R,-\R)$) -- ($(t\i)+(-\R,-\R)$);
}

\foreach \x/\y in {2/3,5/2,5/3,5/4}    
{
\pgfmathtruncatemacro{\yy}{\y - 1}
\node (u) at ($(t)+(\x*2*\R,\yy*2*\R)$) {};

\filldraw [draw=cyan!50, fill=cyan!35] ($(u)+(-\R*0.975,-\R*0.975)$)--($(u)+(-\R*0.975,\R)$) -- ($(u)+(\R*0.975,\R)$)--($(u)+(\R*0.975,-\R*0.975)$) -- ($(u)+(-\R*0.975,-\R*0.975)$);
}

\end{tikzpicture}
\caption{The bar graphs for $\sigma = 321654$ and $\tau = 325614$ and their associated reservoirs.}
\label{fig:comparison}
\end{figure}
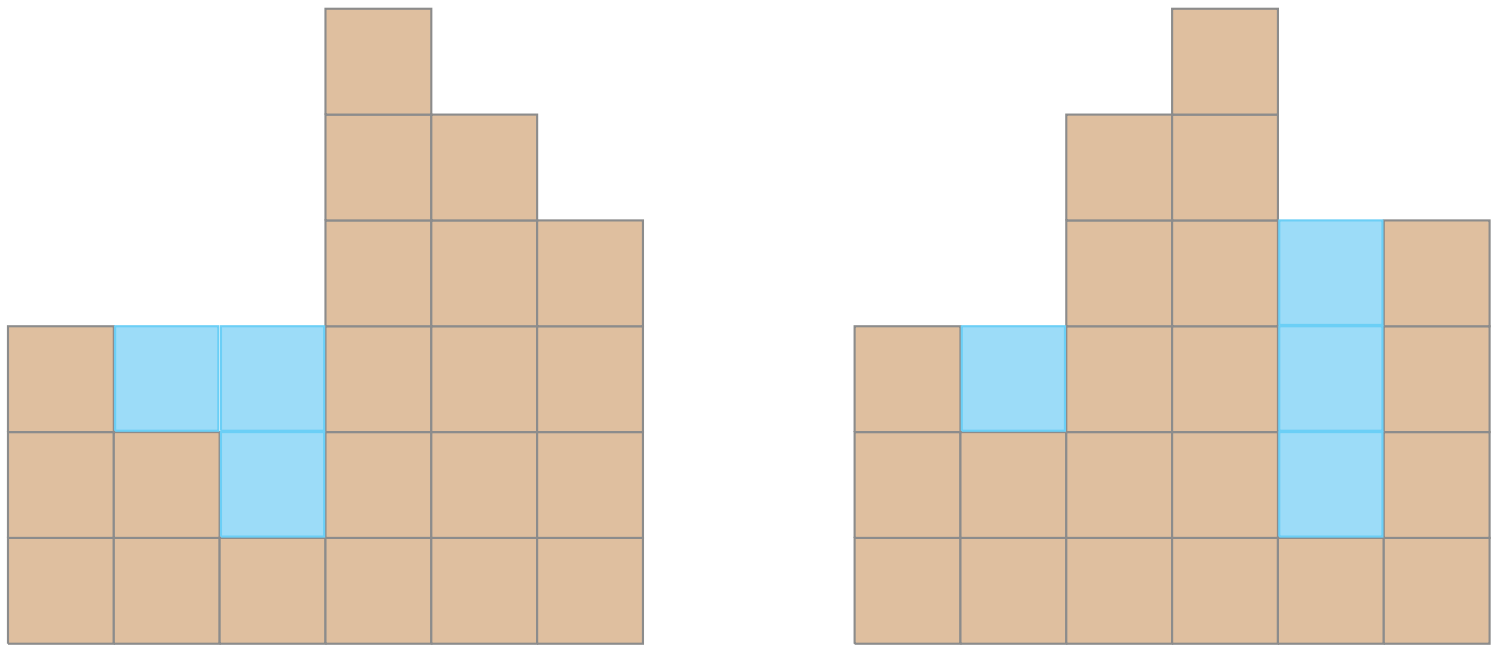

In \cite{bk_permres}, Blecher and Knopfmacher compute the total number of reservoirs summed over all permutations of length $n$. However, not all permutations of length $n$ have the same number of reservoirs. Consider Figure \ref{fig:comparison} wherein two different permutations $\sigma$ and $\tau$ have the same length but differing capacities (3 and 4, respectively) and differing numbers of reservoirs (1 and 2, respectively). This suggests that there is a statistical analysis of the reservoirs in all permutations of a given length may be performed if one were to study their distribution.

In this paper, we will define $R$ to be a function from a permutation $\pi$ to the integers such that $R(\pi)$ is the number of reservoirs in the bar graph formed by $\pi$. Note that the authors of \cite{bk_permres} previously used $R(n)$ to refer to the total number of reservoirs in permutations of length $n$. In other words, $R(n) = \sum_{\pi \in S_n} R(\pi)$. We will exclusively study the properties of $R(\pi)$ so there should be no notational confusion within this work, but a reader familiar with the former paper may recall this conflicting notation.

To more easily capture the distribution of $R(\pi)$ for all $\pi$ of length $n$, we construct the weight enumerator, $A_n(t)$.

\begin{definition} \label{def:we}
    $A_n(t) = \sum_{k=0}^{\lfloor (n-1)/2 \rfloor} a_{n,k} t^k$ is the weight enumerator for the number of reservoirs in all permutations of length $n$. In other words, the coefficient $a_{n,k}$ of $t^k$ is the number of permutations of length $n$ that have $k$ reservoirs, i.e., $a_{n,k} = \# \{\pi \in S_n \mid R(\pi) = k\}$.
\end{definition}

\begin{theorem} \label{thm:we_recur}
    The weight enumerator $A_n(t)$ follows the recurrence 
    \[A_n(t) = n A_{n-1}(t) + 2(n-2) (t-1) A_{n-2}(t) \]
    where $A_0(t) = 0$ and $A_1(t) = 1$.
\end{theorem}

\begin{proof}
Fix a number of reservoirs $k$. The number of permutations of length $n$ with $k$ reservoirs can be calculated recursively by calculating (1) the number of ways to insert $n$ into a permutation of length $n-1$ with $k$ reservoirs such that no new reservoirs are inserted, and (2) the number of ways to insert $n$ into a permutation of length $n-1$ with $k-1$ reservoirs such that one new reservoir is inserted. 

In Case 1, for each permutation of length $n-1$ there are $n$ possible ``insertion positions" for the element $n$. The number of insertions which maintains the number of existing reservoirs is equal to the total number of insertion positions \textit{minus} the number of insertions which adds a reservoir. Note that this quantity is precisely the coefficient for Case 2. So it suffices to calculate the number of ways to insert $n$ which adds a reservoir. 

This quantity is difficult to calculate as it depends heavily on the number of existing reservoirs and their widths. So, we will move one more recursive step backwards and instead consider permutations of length $n-2$. For any permutation of length $n-2$, if $n$ and $n-1$ are inserted with at least one entry between them, then the sandwiched form a new reservoir. There are $\binom{n-1}{2}$ ways to choose which of the two ``gaps" in the permutation of length $n-2$ are chosen for insertion and 2 ways to choose which entry in $\{n,n-1\}$ goes in which position. 

However, this introduces a snag. Consider an example on $n = 5$. Say that we begin with the permutation 123 and we insert 4 into the front so that we obtain 4123. Now we have a reservoir! If we also insert 5 into the middle, we obtain 41523. Now, we have two reservoirs, but we only wanted to consider cases where inserting $n$ and $n-1$ contributes a single new reservoir. If more than one reservoir is added, then these permutations are double counted between the $n-1$ and $n-2$ terms of our recurrence. So, we must subtract off the cases where this double reservoir addition happens, i.e., when $n-1$ and $n$ \textit{each} add a new reservoir.

If $n$ is inserted with a distance at most one from $n-1$, then a new reservoir \textit{must} be added. So the number of ways for two reservoirs to be added is equivalent to the number of ways that the addition of $n-1$ can produce a new reservoir. Using the same argument as above, there are $2 \binom{n-2}{2}$ ways to do this. Then the number of ways that $n$ and $n-1$ can be inserted into a permutation of length $n-2$ where exactly one reservoir is added is $2 \binom{n-1}{2} - 2 \binom{n-2}{2} = 2 (n-2)$. 

Putting all of this together, we have the following:
\begin{align*}
    A_n(t) &=  n \cdot A_{n-1}(t) - 2(n-2) A_{n-2}(t) + 2(n-2) A_{n-2}(t) \cdot t \\ 
    &= n \cdot A_{n-1}(t) + 2(n-2)(t-1) A_{n-2}(t) 
\end{align*}  
\end{proof}

\section{Moments} \label{sec:moms}

\subsection{Factorial Moments} \label{sub:fm}

Recall that for any random variable $X$, the $k$-th factorial moment is the expectation of $X^{\underline{k}} = X(X-1) \cdots (X-k+1)$, i.e., $E[X(X-1) \cdots (X-k+1)]$. Factorial moments are not as mathematically important as the \textit{moments about the mean}, but they are far easier to compute. Once one has explicit expressions for the factorial moments, we (or rather, our computers) can easily ascertain explicit expressions for the \textit{moments about the origin}. These, in turn, inform the calculation of the object of primary interest in this work: \textit{moments about the mean}.

We use the weight enumerator from the previous section to define $\tilde{A}_n(t):=A_n(t)/n!$, the \textit{probability generating function}. Then, dividing both sides of the recurrence for $A_n(t)$ by $n!$ gives rise to the following recurrence for $\tilde{A}_n(t)$:
\[ \tilde{A}_n(t) = \tilde{A}_{n-1}(t) + \frac{2(n-2)}{n(n-1)} (t-1) \tilde{A}_{n-2}(t) \]

Let $b_{j,n}$ denote the $j$-th factorial moment. We then obviously have  $b_{j,n}=\tilde{A}_{n}^{(j)}(1)$. So, diffentiating the recurrence $j$ times (using Leibnitz' rule) and plugging in $t=1$ leads to the ensuing recurrence and subsequent theorem:
\[
b_{j,n}-b_{j,n-1} = \frac{2(n-2)}{n(n-1)}j 
\cdot b_{j-1,n-2} 
\]

\begin{theorem} \label{thm:fm_recur}
The factorial moment $b_{j,n}$ can be expressed recursively as follows:
    \[ b_{j,n} = \sum_{m=1}^{n-2} \frac{2m}{(m+2)(m+1)} j \cdot b_{j-1,m} \]
\end{theorem}

Certainly $b_{0,n} = 1$ for any $n$ as $b_{0,n} = \tilde{A}^{(0)}_n (1) = \tilde{A}_n(1) = 1$. With this initial condition, we aim to produce expressions for $b_{j,n}$ using a specified $j$. Maple easily produced $b_{1,n}$ but failed to even yield $b_{2,n}$. Mathematica was successful with $b_{2,n}$, but then got stuck. Luckily, Carsten Schneider's Mathematica package, \textit{Sigma} saved the day. A text file containing the results up to $j=28$ is recorded in \url{https://sites.math.rutgers.edu/~zeilberg/tokhniot/CarstenBigList28.txt}. A description of \textit{Sigma}'s innerworkings is provided in Section \ref{sec:sigma}.

\subsection{Centering at the Mean} \label{sub:mom_mean}

Once we have explicit expressions for factorial moments, we can use Maple (or Mathematica) to arrive at explicit expressions for the actual moments.

\begin{definition} \label{def:mom_mean}
    The $j$-th \textit{moment} of a discrete random variable $X$ about the mean $\mu$ is defined by \cite{feller}:
    \[ 
    E[(X-\mu)^j] = 
    \sum_{i = 0}^j \binom{j}{i} E[X^i] (-\mu)^{j-i}
    \]
\end{definition}

Note that this formula comes about via the binomial theorem and the linearity of expectation. This formula requires the $i$-th moment about the origin, $E[X^i]$. Luckily, we can also take advantage of our existing work with factorial moments by using the Stirling numbers of the second kind and the linearity of expectation to rewrite $E[X^i]$ like so \cite{stanley}:
\[  
E[X^i] 
= E\left[ \sum_{k=0}^i \genfrac{\{}{\}}{0pt}{}{i}{k} X^{\underline{k}} \right]
= \sum_{k=0}^i \genfrac{\{}{\}}{0pt}{}{i}{k}  E\left[ X^{\underline{k}}
\right]
\]

All together, we then have that the $j$-th moment centered at the mean can be calculated by:
\[ 
E[(X-\mu)^j] = 
\sum_{i = 0}^j \binom{j}{i}  (-\mu)^{j-i} \sum_{k=0}^i \genfrac{\{}{\}}{0pt}{}{i}{k}  E\left[ X^{\underline{k}} \right]
\]

The moments about the mean are calculated according to this formula in the procedure \texttt{ResMoms} in the Maple package \textit{RESERVOIRS} linked in the Appendix. The first few moments and their asymptotics are provided in Section \ref{sec:comps}, but we will first digress to shine some deserved light on \textit{Sigma}.

\section{Using Sigma} \label{sec:sigma}

In the following, we set $F_j(n) := b_{j,n}$ and derive closed form representations for $j=1,\dots,28$. To illustrate the methods used, we work through the case $F_4(n)$ in detail. To this end, we start with the following sum representation given from the recursive definition given in Theorem \ref{thm:fm_recur}
\[ F_4(n)=8
\sum_ {k = 6}^{-2 + 
	n}\frac {6 k} {(1 + k) (2 + 
	k)}\sum_ {l = 4}^{-2 + 
	k}\frac {4 l}{(1 + l) (2 + l)}\sum_ {j = 2}^{-2 + 
	l}\frac{2 j}{(1 + j) (2 + j)}\sum_ {i = 1}^{-2 + j}\frac {i} {(1 + i) (2 + 
	i)}
\]
and apply the naive approach (hereafter referred to as Approach~1). Using partial fraction decomposition and synchronizing the bounds, the sum can be rewritten in terms of harmonic sums; for detailed algorithmic properties and applications to particle physics, we refer to~\cite{Bluemlein:99,Vermaseren:99}. In the special case of positive integers $(a_1,\dots,a_k)$, they are defined by
\[ S_{(a_1, a_2, \dots, a_k)}(n) = \sum_{i=1}^{n} \frac{1}{i^{a_1}} \, S_{(a_2, \dots, a_k)}(i) \]
with the base case $S_{()}=1$. Switching to word notation $S_{a_1, a_2, \dots, a_k}(n):=S_{(a_1, a_2, \dots, a_k)}(n)$, the generalized harmonic numbers of order $a$ take the form
\[ S_a(n)=H_k^{(a)}.\]

More precisely, using, e.g., the command \texttt{TransformToSSums} of Ablinger's package \texttt{HarmonicSums}~\cite{ABS:11}, one obtains the alternative representation
\begin{equation}\label{Equ:LinearSSumExpr}
\begin{split}
F_4(n)=&\frac {16\big (48 - 72 n - 24 n^2 + 
	60 n^3 - 118 n^4 + 317 n^5 - 264 n^6 + 65 n^7\big)} {(-2 + n) (-1 + n)^2 n^4}\\
&-\frac {64\big (6 - 6 n^2 - 19 n^3 + 16 n^4\big) S_ 1 ({n})} {(-1 + 
	n) n^3}-\frac {192\big (-2 - 2 n + 5 n^2\big) S_ 2 ({n})} {n^2}\\
	&-\frac {384 (-1 + 2 n) S_ 3 ({n})} {n}
-384 S_ 4 ({n})+\frac {192\big (-2 - 2 n + 5 n^2\big) S_ {1, 1} ({n})} {n^2}\\
&
+\frac {384 (-1 + 2 n) S_ {1, 2} ({n})} {n}+\frac {384 (-1 + 2 n) S_ {2, 1} ({n})} {n}
+384 S_ {1, 3} ({n})\\
&+384 S_ {2, 2} ({n})
+384 S_ {3, 1} ({n})-\frac {384 (-1 + 2 n) S_ {1, 1, 1} ({n})} {n}
-384 S_ {1, 1, 2} ({n})\\
&-384 S_ {1, 2, 1} ({n})
-384 S_ {2, 1, 1} ({n})
+384 S_ {1, 1, 1, 1} ({n}).
\end{split}
\end{equation}
We note that the resulting harmonic sums satisfy the following relations:
\begin{equation}\label{Equ:Weight4Relations}
\begin{split}
S_ {1, 1} ({n}) &= \frac {1} {2} S_ 1 ({n})^2
+\frac {1} {2} S_ 2 ({n})
\\
S_ {2, 1} ({n}) &= S_ 1 ({n}) S_ 2 ({n})
+S_ 3 ({n})
-S_ {1, 2} ({n})
\\
S_ {2, 2} ({n}) &= \frac {1} {2} S_ 2 ({n})^2
+\frac {1} {2} S_ 4 ({n})
\\
S_ {3, 1} ({n}) &= S_ 1 ({n}) S_ 3 ({n})
+S_ 4 ({n})
-S_ {1, 3} ({n})
\\
S_ {1, 1, 1} ({n})& = \frac {1} {6} S_ 1 ({n})^3
+\frac {1} {2} S_ 1 ({n}) S_ 2 ({n})
+\frac {1} {3} S_ 3 ({n})
\\
S_ {1, 2, 1} ({n}) &= \frac {1} {2} S_ 2 ({n})^2
+\frac {1} {2} S_ 4 ({n})
+S_ 1 ({n}) S_ {1, 2} ({n})
+S_ {1, 3} ({n})
-2 S_ {1, 1, 2} ({n})
\\
S_ {2, 1, 1} ({n}) &= \frac {1} {2} S_ 1 ({n})^2 S_ 2 ({n})
+S_ 1 ({n}) S_ 3 ({n})
+\frac {1} {2} S_ 4 ({n})
-S_ 1 ({n}) S_ {1, 2} ({n})
-S_ {1, 3} ({n})
+S_ {1, 1, 2} ({n})
\\
S_ {1, 1, 1, 1} ({n})& = \frac {1} {24} S_ 1 ({n})^4
+\frac {1} {4} S_ 1 ({n})^2 S_ 2 ({n})
+\frac {1} {8} S_ 2 ({n})^2
+\frac {1} {3} S_ 1 ({n}) S_ 3 ({n})
+\frac {1} {4} S_ 4 ({n}).
\\
\end{split}
\end{equation}
More precisely, the sums on the left-hand side can be expressed in terms of the 7 harmonic sums
\begin{equation}\label{Equ:BasisSumsCase4}
S_ 1 ({n}), S_ 2 ({n}), S_ 3 ({n}), S_ 4 ({n}), S_ {1, 
	2} ({n}), S_ {1, 3} ({n}), S_ {1, 1, 2} ({n}).
\end{equation}
These relations can be found using the \texttt{Sigma} package~\cite{Sigma}, together with an algorithmic proof that the sequences generated by the sums in~\eqref{Equ:BasisSumsCase4} are algebraically independent over the field of sequences generated by the rational functions in ${\mathbb Q}(n)$; for the algorithmic theory, we refer to~\cite{DR2}. More efficiently, they can be derived by exploiting the underlying quasi-shuffle relations of the algebra formed by the iterative sums. The ideas behind this approach were developed in~\cite{Bluemlein:04} and are implemented in the command \texttt{ReduceToBasis} of \texttt{HarmonicSums}. Even better, as shown in~\cite{AS:18}, this construction yields a tower of Karr's $\Sigma$-extensions~\cite{Karr:81} in general --including for significantly more complicated inputs-- which automatically implies algebraic independence as sequences. Substituting these relations into the representations above causes all higher nested sums to cancel, yielding an expression solely in terms of harmonic numbers:
\begin{equation}\label{Equ:F4Solution}
\begin{split}
F_4(n)=&\frac {16\big (48 - 72 n - 24 n^2 + 
	60 n^3 - 118 n^4 + 317 n^5 - 264 n^6 + 65 n^7\big)} {(-2 + n) (-1 + n)^2 n^4}\\
&-\frac {64\big (6 - 6 n^2 - 19 n^3 + 16 n^4\big) S_ 1 ({n})} {(-1 + 
	n) n^3}+\frac {96\big (-2 - 2 n + 5 n^2\big) S_ 1 ({n})^2} {n^2}\\
	&
-\frac {64 (-1 + 2 n) S_ 1 ({n})^3} {n}
+16 S_ 1 ({n})^4+\frac {192 (-1 + 2 n) S_ 1 ({n}) S_ 2 ({n})} {n}
\\
&-\frac {96\big (-2 - 2 n + 5 n^2\big) S_ 2 ({n})} {n^2}
-96 S_ 1 ({n})^2 S_ 2 ({n})+48 S_ 2 ({n})^2\\
&
-\frac {128 (-1 + 2 n) S_ 3 ({n})} {n}
+128 S_ 1 ({n}) S_ 3 ({n})
-96 S_ 4 ({n})
\end{split}
\end{equation}
In total, executing \texttt{TransformToSSums} to obtain~\eqref{Equ:LinearSSumExpr}, running \texttt{ReduceToBasis} to compute the substitution rules in~\eqref{Equ:Weight4Relations}, and collecting terms after substitution to obtain~\eqref{Equ:F4Solution} took 2.9 seconds\footnote{The calculations were carried out on an AMD EPYC 72F3 8-Core processor at 4.1 GHz.}.

Alternatively, one can exploit the recursive definition of the input sum (hereafter referred to as Approach~2). Using the previously computed closed form
\begin{align*}
F_3(n)=&-\frac {8\big (6 - 6 n^2 - 19 n^3 + 16 n^4\big)} {(-1 + n) n^3}
+\frac {24\big (-2 - 2 n + 5 n^2\big) S_ 1 ({n})} {n^2}\\
&-\frac {24 (-1 + 2 n) S_ 1 ({n})^2} {n}
+8 S_ 1 ({n})^3
+\frac {24 (-1 + 2 n) S_ 2 ({n})} {n}\\
&-24 S_ 1 ({n}) S_ 2 ({n})
+16 S_ 3 ({n})
\end{align*}
the next sum $F_4(n)$ can be written as a double sum of the form
$$F_4(n)=\sum_{k=6}^{n-2}\frac{8 i F_3(i)}{(i+1) (i+2)}=\sum_ {k = 6}^{n-2}f(k)$$
with
\begin{align*}
f(k)=&-\frac {64\big (6 - 6 k^2 - 19 k^3 + 16 k^4\big)} {(-1 + k) k^2 (1 + 
	k) (2 + k)}
+\frac {192\big (-2 - 2 k + 5 k^2\big) S_ 1 ({k})} {k (1 + k) (2 + 
	k)}\\
&-\frac {192 (-1 + 2 k) S_ 1 ({k})^2} {(1 + k) (2 + k)}
+\frac {64 k S_ 1 ({k})^3} {(1 + k) (2 + k)}\\
&+\frac {192 (-1 + 2 k) S_ 2 ({k})} {(1 + k) (2 + k)}
-\frac {192 k S_ 1 ({k}) S_ 2 ({k})} {(1 + k) (2 + k)}
+\frac {128 k S_ 3 ({k})} {(1 + k) (2 + k)}.
\end{align*}
At this point, we apply the refined telescoping algorithms~\cite{FastTele} of \texttt{Sigma}, which search for a solution $g(k)$ of the telescoping equation
\begin{equation}\label{Equ:Tele}
	f(k)=g(k+1)-g(k)
\end{equation}
in the underlying difference ring modeling the harmonic numbers $S_1(k),S_2(k),S_3(k)$, or in a suitable extension thereof. In this concrete case, the algorithm extends the difference ring by the harmonic numbers $S_4(k)$ of order 4 and finds the solution\begin{align*}
g(k)=&-\frac {64\big (-3 + k - 14 k^2 + 17 k^3\big)} {(-1 + k) k^2 (1 + k)}
-\frac {64 (-1 + 2 k) (3 + 8 k) S_ 1 ({k})} {k (1 + k)}\\
&+\frac {96 (-1 + 5 k) S_ 1 ({k})^2} {1 + k}
-\frac {128 k S_ 1 ({k})^3} {1 + k}
+16 S_ 1 ({k})^4
-\frac {96 (-1 + 5 k) S_ 2 ({k})} {1 + k}\\
&+\frac {384 k S_ 1 ({k}) S_ 2 ({k})} {1 + k}
-96 S_ 1 ({k})^2 S_ 2 ({k})
+48 S_ 2 ({k})^2\\
&-\frac {256 k S_ 3 ({k})} {1 + k}
+128 S_ 1 ({k}) S_ 3 ({k})
-96
S_4(k).
\end{align*}
Finally, summing the telescoping equation over $k$ from $6$ to $n-2$ yields again the closed form representation~\eqref{Equ:F4Solution}. The timing for this calculation took  $1.0$ seconds. 

To showcase how dramatically Approach~2 outperforms Approach~1 in runtime, we examine the more involved sum $F_{12}(n)$, which has 12 summation quantifiers.
Following the first approach, we apply the command \texttt{TransformToSSums} and obtain after $20044$ seconds an expression in terms of 4095 sums of the form
$$S_{\underbrace{\text{\scriptsize$1,1,1,1,1,1,1,1,1,1,1,1$}}_{12\text{times}}}(n),S_{2,\underbrace{\text{\scriptsize$1,1,1,1,1,1,1,1,1,1,1$}}_{11\text{times}}}(n),\dots,\dots,S_{2}(n),S_{1}(n).$$
Next, we apply \texttt{ReduceToBasis} and obtain in 6349 seconds a table of relations analogous to~\eqref{Equ:Weight4Relations}. This allows expressing these sums in terms of 746 sums whose sequences are algebraically independent of one another. Rewriting the expression in terms of these 746 sums causes all sums to cancel except for the generalized harmonic numbers $S_1(n),\dots,S_{12}(n)$; this simplification took another 1505 seconds.
In summary, simplification in terms of harmonic numbers under Approach~1 took 21551 seconds (about 6 hours).
Under Approach~2, we start from the closed-form representation of $F_{11}(n)$ in terms of $S_1(n),\dots,S_{11}(n)$, which gives the double sum\footnote{One might be tempted to apply \texttt{TransformToSSums} to $F_{12}(n)=\sum_{k=22}^{n-2}f(k)$. We did so and needed 19953 seconds, yielding the same expression in terms of 4095 sums as above; in short, this merely reverts to Approach~1 without any gain.} $F_{12}(n)=\sum_{k=22}^{n-2}f(k)$, where the summand $f(k)$ is expressed in terms of $S_1(k),\dots,S_{11}(k)$ and uses 240\,KB of memory (14 pages in print).
Finally, we compute the closed-form solution $g(k)$ of~\eqref{Equ:Tele} using additionally the harmonic numbers $S_{12}(n)$. Summing this equation over $k$ from $22$ to $n-2$ yields an expression in terms of $S_1(n),\dots,S_{12}(n)$ using 362\,KB (20 pages in print). Computing the telescoping equation took 46 seconds. Note that to obtain the total runtime, one must also sum the runtimes for solving the underlying telescoping problems for all sums $F_{1}(n),\dots,F_{12}(n)$ given in the table
$$\begin {array} {|c||c||c|c|c|c|c|c|c|c|c|c|c|}
\hline
\ell&1 & 2 & 3 & 4 & 5 & 6 & 7 & 8
& 9 & 10 & 11 & 12\\
\hline
\text{time in s}&0.06 & 0.4 & 0.6
& 1.0 & 1.7 &
2.8 & 5.0 & 8.7
& 14 & 18&
29 & 46 \\
\hline
\end {array}$$
to get the full time. This leads to 127 seconds.

Needless to say, the naive Approach~1 is thoroughly outperformed by refined telescoping in the setting of difference rings. To illustrate the benefit of Approach~2, we computed closed-form representations of the $\ell$-fold multi-sum $F_{\ell}(n)(=b_{\ell,n})$ up to $\ell=28$, expressing each $F_{\ell}(n)$ in terms of the harmonic numbers $S_1(n),\dots,S_{\ell}(n)$. The corresponding runtimes for the telescoping algorithms are
$$\begin {array} {|c||c|c|c|c|c|c|c|c|c|c|c|c|c|c|c|c|}
\hline
\ell& 13 & 14 & 15 &16 & 17 & 18 & 19
& 20 & 21 & 22 & 23 & 24 &
25 & 26 & 27 & 28\\
\hline
\text{time in ks}& 0.07
& 0.1&0.2&0.3 & 0.5 & 0.9
& 1.4 & 2.1 &
3.4 & 5.4 & 9.0
& 14 & 22 &
36 & 56 & 85\\
\hline
\end {array}$$
Note that computing the closed form for $F_{28}(n)$ requires 85000\,s (23.6 hours), largely because expression sizes blow up. For example, the closed form for $F_{27}(n)$ (and likewise the summand $f(k)$ of $F_{28}(n)$) requires 46\,MB (4215 pages in print), and the resulting closed form in terms of $S_1(n),\dots,S_{28}(n)$ requires 60\,MB (5622 pages in print).

\section{Computations} \label{sec:comps}
This section tabulates the first few moments (for $0 \leq j \leq 4$) about the mean. Henceforth, $H_n$ denotes the $n$-th harmonic number (aka $\sum_{k=1}^n \frac{1}{k}$) and $H_n^{(r)}$ represents the $r$-th generalized harmonic number (aka $\sum_{k=1}^n \frac{1}{k^r}$). Notably, the presence of harmonic numbers is unsurprising given their presence in Theorem 2.1 of \cite{bk_permres}.

\begin{theorem} \label{thm:b1n}
    The expectation of the number of reservoirs is
    \[ \frac{2(2n-1)}{n} + 2H_n \]
    with asymptotics in $n$ to order 3: 
    \[ 2\ln(n)+2\gamma-4+\frac{3}{n}-\frac{1}{6n^2}  + O\!\left(\frac{1}{n^3}\right) \]
\end{theorem}

\begin{theorem} \label{thm:b2n}
    The variance (aka the 2nd moment about the mean) is 
    \[ -\frac{12}{n^2} + \frac{10}{n} + 2 H_n - 4 H_n^{(2)} \]
    with asymptotics in $n$ to order 3: 
    \[ 2 \ln \! \left(n \right)+2 \gamma -\frac{2 \pi^{2}}{3}+\frac{15}{n}-\frac{85}{6 n^{2}}+O\! \left(\frac{1}{n^{3}}\right) \]
\end{theorem}

\begin{theorem} \label{thm:b3n}
    The 3rd moment (about the mean) is 
    \[ 120 +\frac{64}{n^{3}}-\frac{128 n}{-1+n}+\frac{152}{-1+n}+\frac{48}{\left(-1+n \right) n}+\frac{2}{n}-\frac{180}{n^{2}}-\frac{48}{\left(-1+n \right) n^{3}}+2 H_{n}-12 H_{n}^{(2)}+16 H_{n}^{(3)} \]
    with asymptotics in $n$ to order 3: 
    \[ 2 \ln \! \left(n \right) -8+16 \zeta \! \left(3\right)+2 \gamma -2 \pi^{2}+\frac{39}{n}-\frac{733}{6 n^{2}}+O\! \left(\frac{1}{n^{3}}\right) \]
\end{theorem}

\begin{theorem} \label{thm:b4n}
    The 4th moment (about the mean) is 
    \[ 
    \begin{split}
        1800 & -\frac{2816 n}{-1+n}-\frac{160}{\left(-1+n \right) n}-\frac{1056}{\left(-1+n \right) n^{3}}+2 H_{n}-28 H_{n}^{(2)}+96 H_{n}^{(3)}+\frac{1200}{n^{3}}+\frac{4368}{-1+n}-\frac{1430}{n}-\frac{1224}{n^{2}} \\ 
        & +12 H_{n}^{2}+48 {H_{n}^{(2)}}^{2}-96 H_{n}^{(4)}-\frac{240}{n^{4}}-\frac{384}{n^{2} \left(-1+n \right)}+\frac{384}{n^{4} \left(-1+n \right)}-\frac{144}{n^{2}} H_n -\frac{240}{n} H_n^{(2)}-\frac{1888}{\left(-2+n \right) \left(-1+n \right)^{2}} \\ 
        & +\frac{288}{n^{2}}H_{n}^{(2)} +\frac{120}{n}H_n-48 H_{n} H_{n}^{(2)}-\frac{4224 n^{2}}{\left(-2+n \right) \left(-1+n \right)^{2}}+\frac{5072 n}{\left(-2+n \right) \left(-1+n \right)^{2}}+\frac{960}{\left(-2+n \right) \left(-1+n \right)^{2} n} \\ 
        & +\frac{1040 n^{3}}{\left(-2+n \right) \left(-1+n \right)^{2}}-\frac{384}{\left(-2+n \right) \left(-1+n \right)^{2} n^{2}}-\frac{1152}{\left(-2+n \right) \left(-1+n \right)^{2} n^{3}}+\frac{768}{\left(-2+n \right) \left(-1+n \right)^{2} n^{4}}
    \end{split}
     \]
    with asymptotics in $n$ to order 3: 
    \[ 
    \begin{split}
        12 \ln \! \left(n \right)^{2} & +24 \ln \! \left(n \right) \gamma +12 \gamma^{2}-8 \pi^{2} \ln \! \left(n \right)-8 \pi^{2} \gamma +2 \ln \! \left(n \right)+96 \zeta \! \left(3\right) +\frac{4 \pi^{4}}{15} -\frac{14 \pi^{2}}{3} +2 \gamma  \\
        & + 24-\frac{60 \pi^{2}}{n}+\frac{180 \ln \! \left(n \right)}{n}+\frac{180 \gamma}{n}+\frac{87}{n}+\frac{170 \pi^{2}}{3 n^{2}}+\frac{581}{6 n^{2}}-\frac{170 \ln \! \left(n \right)}{n^{2}}-\frac{170 \gamma}{n^{2}}+O\! \left(\frac{1}{n^{3}}\right)
    \end{split}
     \]
\end{theorem}

Additional expressions and asymptotics were tabulated using the Mathematica package \textit{Sigma} and the Maple package \textit{RESERVOIRS}. Both packages, as well as the data sets of factorial moments and the moments about the mean, are each linked in the Appendix of this paper.

\begin{remark}
    Asymptotic normality can be proven up to the 28th moment. We subsequently conjecture that $R(\pi)$ is asymptotically normal.
\end{remark}

\subsection{Scaled Moments} \label{sub:mom_scaled}
Lastly, we standardize our moment calculations in the following manner. This leaves them scale invariant and offers additional evidence to support the notion that $R(\pi)$ is asymptotically normal.

\begin{definition}
    The \textit{scaled} (aka standardized) $k$-th \textit{moment} about the mean is $\mu_k/\sigma^k$, where $\mu_k$ is the $k$-th moment centered about the mean and $\sigma$ is the standard deviation \cite{weisstein}.
\end{definition}

In the Maple package \textit{RESERVOIRS}, the procedure \texttt{LimStResMoms(J)} returns the limits of the first $J$ scaled moments for $J \leq 11$.

\section{Conclusion} \label{sec:conc}
In this paper, we expanded upon existing enumerative work done by Blecher and Knopfmacher and offer a supplementary statistical analysis of reservoirs in permutations. We began by constructing a weight enumerator, which was then used to identify a recurrence, and then leveraged in a summation form for the factorial moments. A small sample of our computational results are given in Section \ref{sec:comps}, and the interested reader can view additional moments and asymptotics in the documents linked in the Appendix. Our results strongly suggest that the number of reservoirs is asymptotically normal.

\section*{Appendix} \label{sec:appen}
The closed form expressions for the factorial moments were made possible by Carsten Schneider's Mathematica package \textit{Sigma}, available at \url{https://risc.jku.at/sw/sigma/}. The work in this paper is also supported by a Maple package \textit{RESERVOIRS} which was used for preliminary computations, translation of factorial moments to moments about the mean, and asymptotics. This Maple package, along with the text file containing expressions for the factorial moments $b_{j,n}$ for $1 \leq j \leq 28$ as computed by \textit{Sigma} and a sample of Maple's output using this data set can be found at \url{https://sites.math.rutgers.edu/~zeilberg/mamarim/mamarimhtml/reservoirs.html}.

\end{document}